\documentclass[smallextended,envcountsect,envcountsame,runningheads]{svjour3}
\usepackage{amsmath,amssymb,mathtools}
\usepackage[hidelinks]{hyperref}
\newcommand{\R}{\mathbb R}
\newcommand{\F}{\mathcal F}
\newcommand{\E}{\mathcal E}
\newcommand{\T}{\mathsf T}
\newcommand{\doi}[1]{\href{https://doi.org/#1}{doi: #1}}

\DeclareMathOperator*{\argmin}{argmin}
\smartqed

\begin{document}

\title{Sharp Dikin Ellipsoid Bounds at the Analytic Center of Convex Quadratic Inequalities}
\titlerunning{Sharp Dikin Ellipsoid Bounds}
\author{Tongli Zhang \and Yong Xia}
\authorrunning{T. Zhang and Y. Xia}
\institute{T. Zhang \at
School of Mathematics and Physics, Nanjing Institute of Technology,
Nanjing 211167, People's Republic of China
\and
Y. Xia (corresponding author) \at
LMIB of the Ministry of Education, School of Mathematical Sciences,
Beihang University, Beijing 100191, People's Republic of China\\
\email{yxia@buaa.edu.cn}}
\date{}

\maketitle

\begin{abstract}
For a bounded, strictly feasible system of $m$ convex quadratic inequalities, we establish the sharp Dikin inner radius $\sqrt{(m+1)/m}$ at the analytic center. Together with the known outer radius $\sqrt{m^2+m}$, this yields an ellipsoid sandwich with dilation factor $m$, with both radii attained by a single one-dimensional example. Minimizing a quadratic objective over the enlarged inner ellipsoid gives a $1/m^2$ range-approximation guarantee, which is sharp for this algorithm. For two constraints, including the Celis--Dennis--Tapia subproblem, the guarantee improves from $1/6$ to $1/4$. A bidirectional line search raises it to $3/10$ in exact arithmetic. Explicit bounds at approximate analytic centers provide finite-accuracy guarantees for the inner-ellipsoid algorithm.
\end{abstract}

\section{Introduction}
The Hessian of a barrier function defines a local norm and a
corresponding family of Dikin ellipsoids. The classical Dikin inclusion
for a self-concordant barrier places the unit Dikin ellipsoid inside
the closure of the barrier domain~\cite{NN94}. The analytic center,
defined as the minimizer of the barrier when it exists, also provides
a natural center for an outer approximation. Jarre~\cite{Jarre94}
studied two-sided ellipsoidal approximations around the analytic
center for self-concordant barriers. Related results for linear
matrix inequalities appear in~\cite{BE93,BEFB94,BV04}.

For convex quadratic systems, two-sided approximations at the analytic
center were studied by Jarre~\cite{Jarre91} and used by Fu, Luo, and
Ye~\cite{FLY98} to approximate quadratic optimization over an
intersection of ellipsoids. For a system of $m$ convex quadratic
inequalities, Fu, Luo, and Ye paired the unit inner Dikin ellipsoid
with a claimed outer radius of $m$. The difficulty is already visible
for a single ellipsoid. For $(x-c)^\T A(x-c)\le1$ with $A\succ0$,
the logarithmic barrier has Hessian $2A$ at its analytic center $c$,
so the feasible ellipsoid has Dikin radius $\sqrt2$. Zhang and
Xia~\cite{ZX22} used a one-dimensional instance to disprove the
claimed outer bound and corrected the outer radius to
$\sqrt{m^2+m}$. For $m=1$, the corrected outer ellipsoid is exact,
while the unit inner ellipsoid is strictly smaller than the feasible
set. How far can the inner ellipsoid at the analytic center be
enlarged for a system of $m$ convex quadratic inequalities?

We show that the largest universally valid inner radius is $\sqrt{(m+1)/m}$. Together with the corrected outer radius, it gives a dilation factor of exactly $m$. For one constraint, the two radii now coincide at $\sqrt{2}$. For every $m\ge2$, one one-dimensional construction attains both radii simultaneously.

The sharp sandwich also recovers a $1/m^2$ range-approximation guarantee for quadratic optimization over the original feasible set. The algorithm solves a single trust-region subproblem over the enlarged inner ellipsoid, and the geometric example gives its exact worst-case guarantee. For two constraints, the guarantee improves from the limiting value $1/6$ for the unit inner ellipsoid~\cite{ZX22} to $1/4$. One bidirectional line search then raises the exact-arithmetic guarantee to $3/10$. We also give explicit inner and outer radii at approximate analytic centers and obtain finite-accuracy guarantees of $1/m^2-\eta$ for the inner-ellipsoid algorithm.

Section~\ref{sec:geometry} establishes the sharp ellipsoid bounds. Section~\ref{sec:approx} develops their application to quadratic optimization, including the two-constraint case. Section~\ref{sec:inexact} treats approximate analytic centers and inexact trust-region solves. Section~\ref{sec:conclusion} concludes. Appendix~\ref{app:cdt} proves the $3/10$ guarantee.

\section{Sharp ellipsoid bounds}\label{sec:geometry}
Let

\begin{equation}\label{eq:feasible}
 \F=\{x\in\R^n:g_i(x)\ge0\ \forall i\},\quad
 g_i(x)=d_i-c_i^\T x-\tfrac12 x^\T Q_i x,
 \quad Q_i\succeq0.
\end{equation}
Assume that $\F$ is bounded and that there exists $x^\circ$ with $g_i(x^\circ)>0$ for every $i$. The matrices $Q_i$ may be singular, so the formulation includes affine constraints.

Define the logarithmic barrier, its analytic center and Hessian matrix by

\begin{equation}\label{eq:center}
 L(x)=-\sum_{i=1}^m\log g_i(x),\quad
 \bar x=\argmin_{g_i(x)>0\ \forall i}L(x),\quad
 H=\nabla^2L(\bar x).
\end{equation}
Under the stated assumptions, the center exists and is unique, and $H$ is positive definite. Indeed, the barrier diverges at the boundary of its bounded domain. Moreover, a null direction of its Hessian would be a common null direction of all quadratic terms and all constraint gradients, and hence would give an unbounded feasible line. Write the Dikin ellipsoid

\begin{equation}\label{eq:ellipsoid}
 \E_H(\bar x;r)
 =\{\bar x+y:y^\T Hy\le r^2\}.
\end{equation}
At the analytic center, the normalized constraint gradients sum to zero. To use this identity, set

\begin{equation}\label{eq:normalization}
 a_i=\frac{c_i+Q_i\bar x}{g_i(\bar x)},\quad
 B_i=\frac{Q_i}{g_i(\bar x)}\succeq0.
\end{equation}
The analytic-center equation and the Hessian formula give

\begin{equation}\label{eq:identities}
\sum_{i=1}^m a_i=\nabla L(\bar{x})=0,\quad
 H=\sum_{i=1}^m(B_i+a_i a_i^\T).
\end{equation}
For every $y\in\R^n$,

\begin{equation}\label{eq:taylor}
 \frac{g_i(\bar x+y)}{g_i(\bar x)}
 =1-a_i^\T y-\tfrac12 y^\T B_i y.
\end{equation}

The zero-sum identity in~\eqref{eq:identities} bounds each linear term using all the constraint gradients. This yields the following enlargement of the unit inner ellipsoid.

\begin{theorem}[Enlarged inner Dikin ellipsoid]\label{thm:inner}
Under the boundedness and strict-feasibility assumptions above,

\begin{equation}\label{eq:inner}
 \E_H\left(\bar x;\sqrt{\frac{m+1}{m}}\right)\subseteq\F.
\end{equation}
\end{theorem}

\begin{proof}
First suppose $m\ge2$. Fix $y\in\R^n$, and let $t_i=a_i^\T y$. Since $\sum_i t_i=0$, the Cauchy--Schwarz inequality yields, for each $i$,

\begin{equation}\label{eq:t-bound}
 \sum_{j=1}^m t_j^2
 =t_i^2+\sum_{j\ne i}t_j^2
 \ge t_i^2+\frac{(\sum_{j\ne i}t_j)^2}{m-1}
 =\frac{m}{m-1}t_i^2.
\end{equation}
By \eqref{eq:identities} and $B_j\succeq0$,
\begin{equation}\label{eq:Bi}
 \tfrac12y^\T B_i y
 \le \tfrac12y^\T Hy-\tfrac12\sum_{j=1}^m t_j^2.
\end{equation}
Combining \eqref{eq:t-bound} and \eqref{eq:Bi} gives
\begin{equation}\label{eq:complete-square}
 a_i^\T y+\tfrac12y^\T B_i y\le\tfrac12y^\T Hy+t_i-\frac{m}{2(m-1)}t_i^2\le\tfrac12y^\T Hy+\frac{m-1}{2m}.
\end{equation}
The last inequality follows by completing the square. If $y^\T Hy\le(m+1)/m$, the right-hand side of~\eqref{eq:complete-square} is at most $1$. Equation~\eqref{eq:taylor} then implies $g_i(\bar x+y)\ge0$ for every $i$.

If $m=1$, stationarity gives $a_1=0$ and $H=B_1$. Thus $g_1(\bar x+y)/g_1(\bar x)=1-y^\T Hy/2$, and the assertion holds with equality: $\F=\E_H(\bar x;\sqrt2)$.
\qed
\end{proof}

The outer inclusion needed for the sandwich is the corrected bound of Zhang and Xia~\cite{ZX22}.

\begin{proposition}[Outer inclusion {\cite[Theorem~1]{ZX22}}]\label{prop:outer}
Under the same assumptions,
\begin{equation}\label{eq:outer}
 \F\subseteq\E_H(\bar x;\sqrt{m^2+m}).
\end{equation}
\end{proposition}

Combining \eqref{eq:inner} and \eqref{eq:outer} gives
\begin{equation}\label{eq:sandwich}
 \E_H\!\left(\bar x;\sqrt{\frac{m+1}{m}}\right)
 \subseteq\F\subseteq
 \E_H(\bar x;\sqrt{m^2+m}).
\end{equation}
The outer radius is $m$ times the inner radius. When $m=1$, both inclusions are equalities. The following example shows that both radii are sharp for every $m\ge2$.

\begin{example}[Simultaneous sharpness of the two radii]\label{ex:sharp}
Let $n=1$ and $m\ge2$. Define
\[
 g_1(x)=(1-x)(1+x/m),\qquad
 g_i(x)=1+x/m,\quad i=2,\ldots,m.
\]
Then $\F=[-m,1]$ and $\bar x=0$, since all slacks at zero equal $1$ and the normalized gradients sum to zero. The barrier Hessian at zero is
\[
 H=\frac{2}{m}+\left(\frac{m-1}{m}\right)^2+\frac{m-1}{m^2}
 =\frac{m+1}{m}.
\]
The right endpoint has Hessian distance $\sqrt{(m+1)/m}$, and the left endpoint has Hessian distance $\sqrt{m^2+m}$. Thus neither radius in~\eqref{eq:sandwich} can be improved uniformly over the stated class.
\end{example}

Both radii can be approached simultaneously with positive definite constraint Hessians. Replace $g_i(x)$ for $i\ge2$ in Example~\ref{ex:sharp} by $1+x/m-\varepsilon x^2$, with $\varepsilon>0$. The analytic center remains zero, the Hessian becomes $(m+1)/m+2(m-1)\varepsilon$, and the feasible intervals converge to $[-m,1]$ as $\varepsilon\downarrow0$. The Hessian distances of their endpoints therefore converge to the two sharp radii.

\section{Application to quadratic optimization}\label{sec:approx}
The ellipsoid bounds in Section~\ref{sec:geometry} yield an algorithm for minimizing a quadratic over $\F$. We solve a trust-region subproblem over the enlarged inner ellipsoid and use the ratio of the two radii to bound its quality. With two constraints, we further improve the guarantee by searching along the line through the analytic center and the trust-region solution.

For a symmetric matrix $Q$, consider
\begin{equation}\label{eq:problem}
 \min_{x\in\F}q(x),\qquad q(x)=\tfrac12x^\T Qx+c^\T x+c_0.
\end{equation}
Write $q_{\min}$ and $q_{\max}$ for its minimum and maximum on $\F$, respectively. A feasible point $\widehat x$ has range-approximation quality at least $\alpha\in[0,1]$ if
\begin{equation}\label{eq:quality}
 q(\widehat x)-q_{\min}\le(1-\alpha)(q_{\max}-q_{\min}).
\end{equation}
Range-normalized criteria also appear in~\cite{Vavasis92,FLY98,ZX22}. Semidefinite relaxation provides another approach to quadratic optimization over ellipsoidal intersections~\cite{Nest98,Tseng03}.

For a quadratic objective, the two opposite displacements in the inner ellipsoid have the same quadratic term and opposite linear terms. Comparing them gives the following bound in terms of the squared ratio of the two radii.

\begin{lemma}[Quadratic minimization under an ellipsoid sandwich]
\label{lem:sandwich}
Let $K$ be compact and suppose, for some $H\succ0$ and $0<r\le R$,
\[
 \E_H(x_0;r)\subseteq K\subseteq\E_H(x_0;R).
\]
Let $\widehat x$ minimize an arbitrary quadratic function $q(x)$ over $\E_H(x_0;r)$, and let $q_{\min}$ and $q_{\max}$ denote its extrema over $K$. Then, with $\alpha=r^2/R^2$,

\begin{equation}\label{eq:center-guarantee}
 q(\widehat x)\le\alpha q_{\min}+(1-\alpha)q(x_0),
\end{equation}
and hence $\widehat x$ satisfies~\eqref{eq:quality}.
\end{lemma}

\begin{proof}
Choose $x_*\in\argmin_{x\in K}q(x)$ and set $d=x_*-x_0$ and $\theta=r/R\in(0,1]$.
Since $x_0+d=x_*\in K\subseteq\E_H(x_0;R)$, it follows that the points $x_0\pm\theta d\in  \E_H(x_0;r)$. Let $\ell=(c+Qx_0)^\T d$ and $h=\frac{1}{2}d^{\T}Qd$. Write
\[
 q(x_0+td)=q(x_0)+t\ell+t^2h.
\]
At $t=1$, this identity gives $q_{\min}=q(x_0)+\ell+h$. It follows that

\begin{align*}
 q(\widehat x)
 &\le\min\{q(x_0+\theta d),q(x_0-\theta d)\}\\
 &=q(x_0)+\theta^2h-\theta|\ell|\\
 &\le q(x_0)+\theta^2(h+\ell)
 =\theta^2q_{\min}+(1-\theta^2)q(x_0).
\end{align*}
Here $-\theta|\ell|\le\theta^2\ell$ for either sign of $\ell$. Finally, $x_0\in K$ implies $q(x_0)\le q_{\max}$.
\qed
\end{proof}

Applying the lemma to~\eqref{eq:sandwich} gives the guarantee for the enlarged Dikin ellipsoid.

\begin{theorem}[$1/m^2$ range approximation]\label{thm:approx}
Let $\bar x$ and $H$ be defined by~\eqref{eq:center}, and let

\begin{equation}\label{eq:inner-trs}
 \widehat x\in\argmin_x\left\{q(x):
 (x-\bar x)^\T H(x-\bar x)\le\frac{m+1}{m}\right\}.
\end{equation}
Then $\widehat x\in\F$ and

\begin{equation}\label{eq:main-bound}
 \boxed{\quad
 q(\widehat x)-q_{\min}
 \le\left(1-\frac1{m^2}\right)
       \bigl(q(\bar x)-q_{\min}\bigr)
 \le\left(1-\frac1{m^2}\right)(q_{\max}-q_{\min}).\quad}
\end{equation}
\end{theorem}

\begin{proof}
Apply Theorem~\ref{thm:inner}, Proposition~\ref{prop:outer}, and Lemma~\ref{lem:sandwich}, observing that
\[
 \frac{r^2}{R^2}
 =\frac{(m+1)/m}{m^2+m}=\frac1{m^2}.
\qed
\]
\end{proof}
The subproblem~\eqref{eq:inner-trs} is a trust-region subproblem after an invertible affine change of variables. For classical solution methods, see Mor\'e and Sorensen~\cite{MS83}; a polynomial-time analysis for sphere-constrained quadratic programming is provided by Vavasis and Zippel~\cite{VZ90}. Theorem~\ref{thm:approx} imposes no definiteness condition on the objective matrix $Q$ and allows arbitrary linear and constant terms. For $m=2$, it gives a $1/4$ guarantee, or, equivalently, an error coefficient $3/4$. For $m=1$, the inner ellipsoid equals the feasible set and the guarantee is exact.

On the feasible interval of Example~\ref{ex:sharp}, take $q(x)=-x^2$. Then $q_{\min}=-m^2$ and $q_{\max}=0$. The enlarged inner ellipsoid is $[-1,1]$, so its minimizer has objective value $-1$ and range quality $1/m^2$. The unit Dikin ellipsoid is $[-\sqrt{m/(m+1)},\sqrt{m/(m+1)}]$, where the minimum objective value is $-m/(m+1)$. Its minimizer therefore has range quality $1/(m^2+m)$. These are the exact worst-case guarantees for the two algorithms that return a minimizer over their respective inner ellipsoids. The perturbation after Example~\ref{ex:sharp} makes both guarantees asymptotically sharp for positive definite constraint Hessians.

When $m=2$ and one constraint is a Euclidean ball, the problem
includes the Celis--Dennis--Tapia (CDT) subproblem. Bienstock showed
that CDT is solvable in polynomial time by repeated calls to
a quadratic feasibility procedure~\cite{Bienstock16}. Other global
solution methods have been developed for CDT and related
two-constraint problems~\cite{CL17,SNTI16}. The cost of global
optimization can still be substantial. For example, the
two-parameter eigenvalue method of Sakaue et al.~\cite{SNTI16}
has a reported $O(n^6)$ cost at fixed machine precision, dominated
by a generalized eigenvalue problem.

For two constraints, Theorem~\ref{thm:approx} improves the limiting
guarantee of $1/6$ in~\cite{ZX22} to $1/4$. The same trust-region
solution determines a line through the analytic center. Minimizing
the original objective over the feasible segment of that line
improves the guarantee to $3/10$.

\begin{corollary}[$3/10$ range approximation]\label{cor:cdt}
Suppose $m=2$ and let $\widehat x$ be given by~\eqref{eq:inner-trs}. If $\widehat x\ne\bar x$, minimize $q$ over the feasible segment on the line $\bar x+\mathbb R(\widehat x-\bar x)$ and denote the result by $x_{\rm out}$. If $\widehat x=\bar x$, set $x_{\rm out}=\bar x$. Then
\[
q(x_{\rm out})-q_{\min}\le \frac7{10}(q_{\max}-q_{\min}).
\]
\end{corollary}

Each constraint gives a scalar quadratic inequality on the search line. Intersecting the two feasible intervals and minimizing a scalar quadratic over their intersection completes the postprocessing. The proof is given in Appendix~\ref{app:cdt}.

\section{Approximate analytic centers and numerical accuracy}\label{sec:inexact}
The Newton decrement is a standard computable measure of analytic-center accuracy; see~\cite{NN94,Nest95}. We now analyze the inner-ellipsoid algorithm at an approximate analytic center. The following quantitative extension avoids requiring its exact representation. For a strictly feasible point $x_0$, define

\begin{gather}
 a_i=\frac{c_i+Q_ix_0}{g_i(x_0)},\quad B_i=\frac{Q_i}{g_i(x_0)},\quad H_0=\nabla^2L(x_0),\nonumber\\
 s=\nabla L(x_0)=\sum\limits_{i=1}^m a_i,\quad \delta=(s^\T H_0^{-1}s)^{1/2},\nonumber\\
\frac{g_i(x_0+y)}{g_i(x_0)}=1-a_i^\T y-\frac{1}{2}y^\T B_i y .\label{eq:approx-normalization}
\end{gather}

The decrement bounds the error in the zero-sum identity from Section~\ref{sec:geometry}. The next theorem uses this bound to adjust both radii.

\begin{theorem}[Explicit radii at an approximate center]\label{thm:inexact}
Suppose $m\ge2$ and $0\le\delta<1$. Set

\begin{equation} \label{eq:inexact-outer}
 r_m(\delta)=\frac{\sqrt{\delta^2+m(m+1)}-\delta}{m},\quad R_m(\delta)=\frac{m\delta+\sqrt{m^2+m-m\delta^2}}{1-\delta^2}.
\end{equation}
Then

\begin{equation}\label{eq:inexact-sandwich}
 \E_{H_0}(x_0;r_m(\delta))\subseteq\F
 \subseteq\E_{H_0}(x_0;R_m(\delta)).
\end{equation}
Thus exact minimization over the inner ellipsoid gives the guarantee

\begin{equation}\label{eq:alpha-delta}
 \alpha_m(\delta)=\frac{r_m(\delta)^2}{R_m(\delta)^2},
 \quad \lim_{\delta\downarrow0}\alpha_m(\delta)=\frac1{m^2}.
\end{equation}
\end{theorem}

\begin{proof}
First, prove the inner inclusion. For $y\in\R^n$, write $u=(y^\T H_0y)^{1/2}$, $t_i=a_i^\T y$, and $S=\sum\limits_{i=1}^m t_i=s^\T y$. 
Then 
\begin{equation}\label{eq:S-u}
 |S|=|(H_0^{-1/2}s)^\T H_0^{1/2}y|
 \le \|H_0^{-1/2}s\|\|H_0^{1/2}y\|=\delta u.
\end{equation}

For each $i$,
\begin{align}\label{eq:tj2}
 \sum \limits_{j=1}^m t_j^2\ge t_i^2+\frac{(S-t_i)^2}{m-1}.
\end{align}
As in \eqref{eq:Bi}, we can get 
\begin{align}\label{eq:Bi-H}
\frac{1}{2}y^\T B_iy\le \frac{1}{2}y^\T H_0y-\frac{1}{2}\sum\limits_{j=1}^m t_j^2.
\end{align}
From \eqref{eq:tj2} and \eqref{eq:Bi-H}, we obtain
\begin{align*}
 a_i^\T y+\tfrac12y^\T B_i y
 &\le\tfrac12u^2+t_i
       -\tfrac12\left(t_i^2+\frac{(S-t_i)^2}{m-1}\right)\\
       &=\tfrac12u^2-\frac{m}{2(m-1)}(t_i-\frac{m-1+S}{m})^2+\frac{(m-1+S)^2-mS^2}{2m(m-1)}\\
       &\le \tfrac12u^2+\frac{(m-1+S)^2-mS^2}{2m(m-1)}\\
 &=\tfrac12u^2+\frac{m-1+2S-S^2}{2m}\\
 &\le\tfrac12u^2+\frac{m-1}{2m}+\frac{\delta u}{m}.
\end{align*}
The last expression is at most $1$ when $mu^2+2\delta u\le m+1$, which holds for $u\le r_m(\delta)$. By \eqref{eq:approx-normalization}, the inner inclusion holds.

For the outer inclusion, suppose $x_0+y\in\F$ and set $\Delta_i=y^\T B_i y/2$ and $w_i=1-t_i=g_i(x_0+y)/g_i(x_0)+\Delta_i\ge\Delta_i\ge0$. Since $w_i\ge\Delta_i$ and $\sum_{i=1}^m w_i=m-S$, we obtain
\[
 u^2\le m+\sum\limits_{i=1}^mw_i^2
 \le m+\left(\sum\limits_{i=1}^m w_i\right)^2
 =m+(m-S)^2
 \le m+(m+\delta u)^2.
\]
Solving this quadratic inequality in $u\ge0$, using $\delta<1$, gives $u\le R_m(\delta)$. The approximation guarantee follows from Lemma~\ref{lem:sandwich}.
\qed
\end{proof}

\begin{remark}[Accuracy of the inner trust-region solve]\label{rem:accuracy}
Let $q_{\E,\min}$ and $q_{\E,\max}$ denote the extrema over the inner ellipsoid in~\eqref{eq:inexact-sandwich}. If a feasible inner solution $\widetilde x$ satisfies
\[
 q(\widetilde x)-q_{\E,\min}
 \le\tau(q_{\E,\max}-q_{\E,\min}),
\]
then, since the inner ellipsoid is contained in $\F$,
\[
 q(\widetilde x)-q_{\min}
 \le\bigl(1-\alpha_m(\delta)+\tau\bigr)
       (q_{\max}-q_{\min}).
\]
Hence any guarantee $1/m^2-\eta$, with $0<\eta<1/m^2$, follows by choosing the center and inner-solve accuracies so that $\alpha_m(\delta)-\tau\ge1/m^2-\eta$. Under the standard input and initialization assumptions used to compute approximate analytic centers and solve trust-region subproblems, these accuracy requirements can be met by the corresponding polynomial-time procedures; see~\cite{NN94,FLY98}. The exact-center theorem alone should not be interpreted as assuming exact computation of an arbitrary irrational analytic center.
\end{remark}

The radius bound controls the error from using an approximate center, while the preceding remark controls the trust-region solve. The following corollary allocates half the error budget to each.

\begin{corollary}[Finite-accuracy guarantee]
For $m\ge2$ and $0<\eta<1/m^2$, choose a strictly feasible center with $\delta<1$ such that $\alpha_m(\delta)\ge 1/m^2-\eta/2$, and solve the inner trust-region problem to relative range accuracy $\tau\le\eta/2$. Then the output is feasible and has range quality at least $1/m^2-\eta$.
\end{corollary}

\begin{proof}
The choice of $\delta$ exists by continuity at zero in~\eqref{eq:alpha-delta}. Apply Remark~\ref{rem:accuracy}.
\qed
\end{proof}

\section{Conclusion}\label{sec:conclusion}

The logarithmic barrier of a bounded, strictly feasible system of $m$ convex quadratic inequalities has a sharp inner Dikin radius of $\sqrt{(m+1)/m}$ at its analytic center. With the corrected outer radius, the resulting sandwich has dilation factor $m$, and both radii are attained by the same one-dimensional construction. The sandwich yields a sharp $1/m^2$ range guarantee for direct minimization over the enlarged inner ellipsoid. Explicit radius bounds at approximate centers extend this guarantee to finite-accuracy computations.

For two constraints, one bidirectional line search improves the range guarantee from $1/4$ to $3/10$ in exact arithmetic. A natural next question is to determine the sharp worst-case guarantee of the same one-dimensional postprocessing step for an arbitrary number of convex quadratic constraints.

\medskip
\noindent\textbf{Funding.} \\
This work was supported by Grant No.~12631012 from the National Natural Science Foundation of China and by the Nanjing Institute of Technology University Scientific Research Fund (YKJ202350).

\medskip
\noindent\textbf{Disclosure}\\
During the preparation of this manuscript, the authors used generative AI-assisted tools for
language refinement, manuscript formatting, reference organization, and proof checking. The authors reviewed
and revised all AI-assisted content and take full responsibility for the accuracy, analyses,
and conclusions presented in this work.

\appendix
\section{Proof of Corollary~\ref{cor:cdt}}\label{app:cdt}

Use the coordinates $y=H^{1/2}(x-\bar x)$ and subtract $q(\bar x)$
from the objective. The inner and outer radii in these coordinates
are $r=\sqrt{3/2}$ and $2r$. If the inner solution is an unconstrained
minimizer, the result is immediate. Otherwise, write it as $re$,
where $\|e\|=1$. The trust-region optimality conditions give a
positive multiplier $\lambda$ and a matrix $P\succeq0$ such that
\[
 q(y)=\tfrac12(y-re)^\T P(y-re)
      -\tfrac12r^2e^\T Pe-\tfrac{\lambda}{2}\|y\|^2.
\]
Divide the objective by $\lambda$ and set $z=e^\T Pe/\lambda$.
Then
\[
 q(te)=\tfrac12(z-1)t^2-rzt,\qquad
 q_{\min}\ge-\tfrac12r^2(4+z).
\]
If $z\ge1/2$, evaluation at $\pm re$ gives
$q_{\max}\ge r^2(3z-1)/2$ and
$q(x_{\rm out})\le-r^2(1+z)/2$. Substitution in the range ratio
gives a lower bound of $4z/(3+4z)\ge2/5$. In this substitution,
the ratio formed with the lower bound on $q_{\min}$ and the
upper bound on $q(x_{\rm out})$ is nondecreasing in $q_{\max}$.

Suppose $0\le z<1/2$ and set $a=rz/(1-z)$. Then $a<r$, so $-ae$
is feasible. Completing the square gives
\[
 q(-ae)-q(te)=\tfrac12(1-z)(t+a)^2,\qquad
 q(-ae)-q_{\min}\le\tfrac12(1-z)(4r^2+5ra+a^2).
\]
Let $u\le\ell$ be the distances from the origin to the feasible
endpoints on the line. The ellipsoid sandwich gives
$r\le u\le\ell\le2r$. For either orientation of the line, the
larger squared distance of the two endpoint parameters from $-a$
is at least $\max\{(u+a)^2,(\ell-a)^2\}$. It thus suffices to prove
\begin{equation}\label{eq:cdt-endpoint-bound}
 \max\{(u+a)^2,(\ell-a)^2\}
 \ge \tfrac3{10}(4r^2+5ra+a^2).
\end{equation}
Indeed, this yields $q(-ae)-q(x_{\rm out})\ge
\tfrac3{10}(q(-ae)-q_{\min})$, and $q_{\max}\ge q(-ae)$.

Subtract the right-hand side of~\eqref{eq:cdt-endpoint-bound}
from each squared term. The resulting expression for $(u+a)^2$
is increasing in $a\ge0$, since its derivative is
$2u-3r/2+7a/5>0$. The expression for $(\ell-a)^2$ is decreasing
on $[0,(\ell-u)/2]$, where $a\le r/2$ and its derivative is
$-2\ell-3r/2+7a/5<0$. Since the two expressions agree at
$a=(\ell-u)/2$, their maximum is smallest at that point.

Orient the line temporarily so that its positive endpoint is at
distance $u$, and let $p=1/u$ and $b=1/\ell$. The normalized
constraint slacks have the form $1-\xi t-\beta_1t^2/2$ and
$1+\xi t-\beta_2t^2/2$, with $\beta_1,\beta_2\ge0$ and
$2\xi^2+\beta_1+\beta_2=1$ by~\eqref{eq:identities}.
If one constraint determines both endpoints, its linear coefficient
has absolute value $p-b$ and its Hessian coefficient is $2pb$.
Hence $1\ge 2(p^2+b^2-pb)$. If distinct constraints determine
the endpoints, label the positive endpoint's constraint first.
The two endpoint equations give
\[
 1=2\xi^2+2p^2+2b^2-2(p-b)\xi
 \ge 2(p^2+b^2)-\tfrac12(p-b)^2
 \ge 2(p^2+b^2-pb),
\]
where the final inequality uses $b\le p\le2b$. Writing
$s=\ell-u$, we obtain $u\ell\ge1+\sqrt{1+2s^2}$ in either case.

At $a=s/2$ the left-hand side of~\eqref{eq:cdt-endpoint-bound}
is $u\ell+s^2/4$. Substituting the product bound and setting
$v=s/r$ reduces the required inequality to
\[
 80\sqrt{1+3v^2}-64-90v+21v^2\ge0.
\]
By Cauchy--Schwarz, $\sqrt{1+3v^2}\ge 5/6+19v/20$, since
$(5/6)^2+(19/20)^2/3<1$. The left-hand side is therefore at least
$21v^2-14v+8/3=21(v-1/3)^2+1/3>0$. This proves
\eqref{eq:cdt-endpoint-bound} and completes the proof.

\end{document}